\documentclass[11pt,reqno]{amsart}
\usepackage[T1]{fontenc}
\usepackage{lmodern,mathtools,amssymb}
\usepackage[expansion=false]{microtype}
\usepackage[a4paper,margin=26mm]{geometry}

\usepackage{xcolor}
\usepackage[hidelinks]{hyperref}
\newtheorem{theorem}{Theorem}[section]
\newtheorem{lemma}[theorem]{Lemma}
\newtheorem{corollary}[theorem]{Corollary}

\theoremstyle{remark}
\newtheorem{remark}[theorem]{Remark}
\DeclareMathOperator{\inc}{inc}
\numberwithin{equation}{section}
\author{Oleg Pikhurko}
\address{Mathematics Institute and DIMAP, University of Warwick,
Coventry CV4 7AL, UK}
\email{o.pikhurko@warwick.ac.uk}
\title{Size Ramsey numbers of stars versus $k$-chromatic graphs}
\date{\today}

\renewcommand{\varnothing}{\emptyset}
\newcommand{\hide}[1]{}

\begin{document}

\begin{abstract}
This note proves that for every $k\ge 4$ the size Ramsey number of the $n$-edge star $K_{1,n}$ versus a fixed $(k+1)$-chromatic graph is  $((k^2-1)/2+o(1))n^2$ as $n\to\infty$. This
complements the previously known results for $k\le 3$. The same asymptotic value holds for the $k$-colour vertex size Ramsey number of $K_{1,n}$.
\end{abstract}

\maketitle
\raggedbottom
\section{Introduction}

For graphs $G,F_1,\ldots,F_t$, write $G\to(F_1,\ldots,F_t)$ if every
colouring of $E(G)$ with colours in $[t]:=\{1,\ldots,t\}$ yields a (not necessarily induced)
copy of $F_i$ in colour $i$ for some $i\in[t]$. The \emph{Ramsey number} $r(F_1,\ldots,F_t)$ is the least
$N$ such that $K_N\to(F_1,\ldots,F_t)$. The \emph{size Ramsey number}
$\hat r(F_1,\ldots,F_t)$ is the minimum number of edges $e(G)$ in
a graph $G$ with $G\to(F_1,\ldots,F_t)$.

Size Ramsey
numbers were introduced by Erd\H{o}s, Faudree, Rousseau and Schelp~\cite{ErdosFaudreeRousseauSchelp78}. For the star $K_{1,n}$ with $n$ leaves and the
clique $K_{k+1}$ with $k+1$ vertices, they~\cite[Theorem~8]{ErdosFaudreeRousseauSchelp78} showed that $\hat r(K_{1,n},K_{k+1})$ grows
quadratically with $n$ for each fixed $k\ge2$. 

An upper bound is given by the following construction.
Let $S_k(n)$ be the graph obtained by joining every vertex of a
clique $C$ of order $(k-1)n+1$ to every vertex of an independent
set of size $n$. We call $S_k(n)$ the \emph{split construction}.
To see that $S_k(n)\to(K_{1,n},K_{k+1})$, consider an arbitrary blue--red edge
colouring with no blue $K_{1,n}$. Repeatedly choose a vertex of $C$
and delete it together with its remaining blue neighbours. Each step
deletes at most $n$ vertices, so we can choose $k$ vertices of $C$
and still have at least one vertex of the graph left. Since each chosen vertex
is joined in red to all vertices surviving that step, the $k$ chosen
vertices together with any remaining vertex form a red $K_{k+1}$.
Hence
\[
 \hat r(K_{1,n},K_{k+1})\le e(S_k(n))=\binom{kn+1}{2}-\binom n2 .
\]

We will prove a lower bound matching this upper bound asymptotically for each fixed $k\ge 3$. In fact, we will prove a stronger result about the following vertex-colouring problem.

For positive integers $k$ and $n$, let $\mathcal B_k(n)$ consist
of all graphs $G$ in which every $k$-colouring of the vertices
yields a monochromatic $K_{1,n}$.
Equivalently, in every partition of $V(G)$ into $k$ (possibly empty)
parts, some part induces a graph of maximum degree at least $n$. Put
\begin{equation}\label{eq:def-b}
 b_k(n):=\min\{e(G):G\in\mathcal B_k(n)\}.
\end{equation}
In the terminology of Dudek and Lesniak~\cite[p.~1753]{DudekLesniak16},
this is the \emph{vertex size Ramsey number} of $K_{1,n}$ in $k$
colours.

Every graph $G$ with $G\to(K_{1,n},K_{k+1})$ belongs to
$\mathcal B_k(n)$. Indeed, if $G\notin\mathcal B_k(n)$, take a
partition into $k$ parts each inducing a graph of maximum degree
less than $n$; colour the edges within the parts blue and those
between parts red. 
There is no blue $K_{1,n}$, and the red graph is $k$-partite, so it contains no $K_{k+1}$. 
Consequently,
\begin{equation}\label{eq:split}
 b_k(n)\le\hat r(K_{1,n},K_{k+1})\le e(S_k(n))
 =\frac{k^2-1}{2}n^2+\frac{k+1}{2}n .
\end{equation}

Erd\H{o}s~\cite[p.~333]{Erdos81} speculated that $b_2(n)=e(S_2(n))$ for $n\ge 3$. Faudree and Sheehan~\cite[Conjecture~1]{FaudreeSheehan83} conjectured that $\hat r(K_{1,n},K_{k+1})=e(S_k(n))$ for every $k\ge2$ and $n\ge k+1$. 
%Miralaei, Omidi and Shahsiah~\cite{MiralaeiOmidiShahsiah16} determined $\hat r(K_{1,n},K_{k+1})$ for every fixed $n\ge2$ if $k$ is sufficiently large.
However, it was shown in~\cite[Theorem~1]{Pikhurko01} that each of $b_2(n)$ and $\hat r(K_{1,n},K_3)$
is $n^2+\Theta(n^{3/2})$. In the next case, the author~\cite[Theorem~7.1]{Pikhurko03} proved that $b_3(n)=(4+o(1))n^2$; thus~\eqref{eq:split} is asymptotically tight then.
For $k=4$, the general estimate in~\cite[Equations (11)--(12)]{Pikhurko03}
gives $b_4(n)\ge (7.477+o(1))n^2$, while $e(S_4(n))=(7.5+o(1))n^2$.
The main result of this paper is an asymptotically tight lower bound on $b_k(n)$ for each fixed $k\ge 4$ as $n\to\infty$, which also determines the asymptotic behaviour of $\hat r(K_{1,n},K_{k+1})$. Since the proof works for $k=3$ as well, we include this case (for which the leading term was already known) for ease of reference.

\begin{theorem}\label{thm:main}
For every integer $k\ge3$ there is a constant $C_k>0$ such that,
for every positive integer $n$,
\begin{equation}\label{eq:main}
  b_k(n)\ge \frac{k^2-1}{2}\,n^2-C_kn^{3/2}.
\end{equation}
In particular, $\lim_{n\to\infty}b_k(n)/n^2=\lim_{n\to\infty}\hat r(K_{1,n},K_{k+1})/n^2=(k^2-1)/2$.
\end{theorem}

\hide{
The author and Thomason~\cite[Corollary~11]{PikhurkoThomason02}
considered the stronger requirement that \emph{every} set of at least
$|V(G)|/k$ vertices contain a $K_{1,n}$. This implies the partition
condition by considering a largest part. They proved that, for each
fixed $k\ge2$, the minimum number of edges under this requirement is
asymptotic to $(k^2-1)n^2/2$. Thus the stronger requirement changes
the leading term only for $k=2$.}

Theorem~\ref{thm:main} has the following consequence for size Ramsey numbers.
\begin{corollary}\label{cor:ramsey}
Let $s\ge4$ be fixed and let $(F_n)_{n\ge1}$ be a sequence of
$s$-chromatic graphs of order $o(\log n)$. Then
\begin{equation}\label{eq:ramsey}
 \hat r(K_{1,n},F_n)=\left(\frac{s(s-2)}2+o(1)\right)n^2.
\end{equation}
\end{corollary}

For $F_n=F$ independent of $n$, this settles the conjecture from~\cite[Conjecture~1]{Pikhurko00}.
Note that, for any sequence of $3$-chromatic graphs $F_n$, we have $\hat r(K_{1,n},F_n)=(1+o(1))n^2$, under the same restriction
on the order of $F_n$, see~\cite[Corollary~1]{Pikhurko01}. For a fixed
bipartite graph $F$, the ratio $\hat r(K_{1,n},F)/n$ has a finite
limit, as shown in~\cite[Theorem~3.3]{Pikhurko02}.

\section{Notation and preliminaries}\label{sec:notation}

%We use $\log$ for the natural logarithm.
Subscripts on an $O()$-term
indicate parameters on which the implicit constant may depend.

All graphs are finite, simple and undirected. For a graph $F$, its
\emph{order} is $|V(F)|$ and its \emph{size} is $e(F):=|E(F)|$.
For $S\subseteq V(F)$, write $F[S]$ for the subgraph induced by $S$ and denote
$F-S:=F[V(F)\setminus S]$. Write $N_F(v)$ for the set of neighbours
of a vertex $v$ and $d_F(v):=|N_F(v)|$ for its degree. Let $\Delta(F):=\max \{d_F(v):v\in V(F)\}$ denote the maximum degree of~$F$. 
%We agree that the graph with empty vertex set has maximum degree $0$.
We write $d_S(v):=|N_F(v)\cap S|$ when the graph is clear. 
%The \emph{complement} $\overline F$ has as edges the missing unordered pairs of distinct vertices of $F$. 
For disjoint vertex sets $P,Q\subseteq V(F)$ write $e(P,Q)$ for the number of
edges between them. We let $\inc_F(P)$ denote the number of edges of
$F$ with at least one end in $P$, each counted once. Thus
$\inc_F(P)=e(F)-e(F-P)$.
The \emph{join} of two vertex-disjoint graphs is obtained from their
union by adding every edge between the two vertex sets. A vertex is
\emph{universal} if it is adjacent to all other vertices. 

We shall use two elementary properties of $\mathcal B_r(m)$. The first one states that
\begin{equation}\label{eq:lovasz}
 F\in\mathcal B_r(m)\quad\Longrightarrow\quad \Delta(F)\ge rm .
\end{equation}
Indeed, choose a partition of $V(F)$ into $r$ parts minimising the number of edges inside
its parts. Some vertex $v$ has at least $m$ neighbours in its own part.
Moving $v$ to any other part shows that it has at least as many neighbours
there, proving~\eqref{eq:lovasz}. 
Secondly, for $r\ge2$ we have
\begin{equation}\label{eq:spare}
 F\in\mathcal B_r(m),\quad S\subseteq V(F),\quad |S|\le m
 \quad\Longrightarrow\quad F-S\in\mathcal B_{r-1}(m).
\end{equation}
Indeed, $S$ can be used as one colour class, since it spans no $K_{1,m}$.

We will use the following form of discrepancy rounding. Note that its error term depends
only on the number of sets but not on the cardinality of the ground set.

\begin{lemma}\label{lem:rounding}
There is an absolute constant $K$ such that, for any 
subsets $E_1,\ldots,E_h$ of a finite set $X$ and any vector
$p=(p_x)_{x\in X}$ in $[0,1]^X$, there is a set $Y\subseteq X$ with
\begin{equation}\label{eq:discrepancy}
 \Big|\,|E_i\cap Y|-\sum_{x\in E_i}p_x\,\Big|\le K\sqrt h,
 \qquad\text{for each $i\in [h]$.}
\end{equation}
\end{lemma}

\begin{proof}
Let $K$ be the absolute constant returned by Spencer's Rounding Theorem~\cite[Corollary~8]{Spencer85}. 
Take any sets and a vector as in the lemma. Assume that $h\ge1$ as otherwise there is nothing to prove. Let $A$ be the incidence $(h\times |X|)$-matrix of the given sets,
with its columns indexed by $X$.

First we round all but at most $h$ columns, that is, decide on the inclusion into $Y$ for all but at most $h$ elements of $X$. We use the simple argument from the proof of~\cite[Theorem~9]{Spencer85}. Choose a
vector $z\in[0,1]^X$ with $Az=Ap$ such that the size of $X':=\{x\in X:0<z_x<1\}$ is
smallest possible. Let $A'$ be the submatrix of $A$ consisting of the columns indexed by $X'$.  If we  had $|X'|>h$ then the columns in $A'$ would be linearly dependent and we
could then move $z$ in a non-zero direction supported on these
coordinates without changing $Az$, until another coordinate of $z$ became $0$
or $1$, a contradiction to the minimality of $|X'|$. Thus at most $h$ coordinates of $z$ are fractional.

Apply 
Spencer's Rounding Theorem~\cite[Corollary~8]{Spencer85} to $A'$ and $p':=(z_x)_{x\in X'}$ to obtain a vector $z'\in \{0,1\}^{X'}$ such that $|A'z'-A'p'|_\infty\le K\sqrt h$. (More precisely, since~\cite[Corollary~8]{Spencer85} is stated for square matrices only, we apply it to $A'$ with $h-|X'|$ zero columns added.) Let 
\[
Y:=\{x\in X\setminus X':z_x=1\}\cup\{x\in X':z'_x=1\}.
\] Then $|E_i\cap Y|$ differs from $\sum_{x\in E_i}p_x$ by at most $K\sqrt h$ for each $i\in [h]$, as required.\end{proof}

\begin{remark}
One can replace the application of Spencer's Rounding Theorem in the proof of Lemma~\ref{lem:rounding}
by independently including each $x\in X'$ into $Y$ with probability $z_x$, applying the Chernoff bound to $|E_i\cap Y|$ and then taking a union bound
over all $i\in [h]$. This would give a weaker error term with an extra factor $\sqrt{\log h}$ for large $h$.  Since $h=O(n)$ in our applications of Lemma~\ref{lem:rounding}, the total error in our final bound~\eqref{eq:main} would be $O(n^{3/2}\sqrt{\log n})$ then.
\end{remark}
\section{Deleting a prescribed set}\label{sec:delete}

As we already observed in~\eqref{eq:spare}, if $G\in\mathcal B_{r}(m)$ and $S\subseteq V(G)$ has at most $m$ vertices, then $G-S\in \mathcal B_{r-1}(m)$, by making $S$ a separate colour class. The Ramsey property of $G-S$ can be strengthened if $|S|$ is smaller than $m$ and we have an upper bound on the maximum degree of $G$, by making a random set of vertices in $V(G)\setminus S$ of appropriate density have the same colour as $S$. This is the content of Lemma~\ref{lem:delete} below, with its proof being an adaptation of the argument in the proof of~\cite[Lemma~4.1]{Pikhurko03}. Since we will apply it to some induced subgraphs $F\in \mathcal B_r(m)$, with $m\ge n$, of the initial graph $G\in\mathcal B_k(n)$ with at most $Cn^2$ edges, we state a version with two parameters $m$ and $n$ that formally applies in all such cases.

%This will be used in Section~\ref{sec:main} to delete a small set of vertices from a graph with bounded size without losing too much on the star size.

\begin{lemma}\label{lem:delete}
Let $r\ge2$, $F\in\mathcal B_r(m)$, $m\ge n$ and $e(F)\le Cn^2$.
Let $D\ge\Delta(F)$ and let $S\subseteq V(F)$ have size $s\le m$.
Then $F-S\in\mathcal B_{r-1}(m')$ for some integer $m'\ge m$ with
\begin{equation}\label{eq:delete}
 m'\ge\frac{m(D-s)}{D-m}-O_C(\sqrt n).
\end{equation}
\end{lemma}

\begin{proof}
By~\eqref{eq:lovasz}, $D\ge rm\ge2m$. Let $K$ be the absolute
constant given by Lemma~\ref{lem:rounding}, and put
$\ell:=1+\lceil K\sqrt{4Cn}\,\rceil=O_C(\sqrt n)$.
If $m-s\le2\ell$, take $m':=m$ by~\eqref{eq:spare}. Indeed,
$m(D-s)/(D-m)-m=m(m-s)/(D-m)\le2\ell$.

Assume now that $m-s>2\ell$. Put
\begin{equation}\label{eq:transfer-parameters}
 p:=\frac{m-s-2\ell}{D-s},\qquad q:=1-p\qquad\text{and}\qquad
 m_0:=\left\lfloor\frac{m-2\ell}{q}\right\rfloor .
\end{equation}
Then $0<p<1$ and $m_0\ge1$. 

Let us show that $F-S\in\mathcal B_{r-1}(m_0)$. Suppose on the contrary that $F-S$ has a vertex
$(r-1)$-colouring in which each vertex has fewer than $m_0$
neighbours of its colour. For each $v\in V(F)$ with $d_F(v)\ge m$,
consider the set $N_F(v)\setminus S$. For each such $v\in V(F)\setminus S$,
also consider the set of its neighbours of its own colour in $F-S$.
There are at most $2e(F)/m\le2Cn$ vertices of degree at least $m$,
so we have at most $4Cn$ sets. Applying Lemma~\ref{lem:rounding} to these subsets
of $V(F)\setminus S$ with every coordinate equal to $p$, choose
$Y\subseteq V(F)\setminus S$ such that
\begin{equation}\label{eq:round}
 \bigl|\,|Y\cap E|-p|E|\,\bigr|<\ell,
 \qquad\text{for every one of these sets $E$.}
\end{equation}
Give $S\cup Y$ a new colour. By~\eqref{eq:round}, each $v$ with
$d_F(v)\ge m$ has at most
\[
 d_S(v)+p(d_F(v)-d_S(v))+\ell
 \le (1-p)s+pD+\ell=m-\ell
\]
neighbours of the new colour. If such a vertex $v$ retains its old colour, it has
at most $q(m_0-1)+\ell<m$ neighbours of that colour, again
by~\eqref{eq:round}. Vertices of degree less than $m$ cannot be
centres of a copy of $K_{1,m}$. This contradicts
$F\in\mathcal B_r(m)$, so $F-S\in\mathcal B_{r-1}(m_0)$. 

Together with~\eqref{eq:spare}
this allows us to take $m':=\max\{m,m_0\}$. It remains to verify~\eqref{eq:delete}. We have
by~\eqref{eq:transfer-parameters} that
\[
 \frac{m(D-s)}{D-m}-\frac{(m-2\ell)(D-s)}{D-m+2\ell}
 =\frac{2\ell D(D-s)}{(D-m)(D-m+2\ell)}\le8\ell ,
\]
since $D-m\ge D/2$. Taking the integer part in the definition of $m_0$ subtracts less than $1$, so~\eqref{eq:delete} holds.
\end{proof}

\section{Degrees along the deletion order and the new key idea}\label{sec:successive}

Given a graph $F$, repeatedly for $i=1,\dots,|V(F)|$, delete a vertex $v_i$ of maximum current degree,
breaking ties arbitrarily. Let 
\[
D_i:=\Delta(F-\{v_1,\dots,v_{i-1}\})=d_{F-\{v_1,\dots,v_{i-1}\}}(v_i), \qquad \text{for $1\le i\le |V(F)|$,}
\] 
be the maximum degree after $i-1$ deletions
 in this order, which we fix and call the \emph{deletion order}. If $P=\{v_1,\dots,v_u\}$ consists of the first $u$ deleted vertices, then
\begin{equation}\label{eq:incident-sum}
 \inc_F(P)=\sum_{i=1}^{u}D_i,
\end{equation}
since each edge meeting $P$ is counted when its first end is deleted.

The next two lemmas contain the (surprisingly simple) new key idea that allows us to prove Theorem~\ref{thm:main}, assuming some of the previous results. Informally speaking, we take the obvious approach based on~\eqref{eq:incident-sum} with the new twist being that we estimate each $D_i$ based on the previous values spaced by $n$ apart (and using Lemma~\ref{lem:delete} to set up the proof when we start with the first degree $D_a$ of this sequence). The author's experiments with AI indicate that the spacing being exactly $n$ can be decreased to a smaller gap, provided the extra probabilistic argument of Lemma~\ref{lem:delete} is added. However, the proof becomes more complicated so we stay with the much cleaner current version. The example in Section~\ref{sec:conclusion} (namely, the inequality in~\eqref{eq:pointwise}) shows that summing
separate lower bounds for each $D_i$
cannot yield the correct leading term in Theorem~\ref{thm:main}.

\begin{lemma}\label{lem:blocks}
If $r\ge1$, $F\in\mathcal B_r(m)$, $m\ge n$ and $e(F)\le Cn^2$, then
\begin{equation}\label{eq:blocks}
 \sum_{j=0}^{r-1}D_{jn+1}\ge r^2m-\binom r2 n-O_{C,r}(\sqrt n).
\end{equation}
\end{lemma}

\begin{proof}
We use induction on $r$. By~\eqref{eq:lovasz}, $D_1\ge rm$, so all
indices in~\eqref{eq:blocks} exist and the case $r=1$ follows.
Let $r\ge2$ and put $D:=D_1$. By Lemma~\ref{lem:delete}, deleting
the first $n$
vertices leaves a graph in $\mathcal B_{r-1}(m')$, where $m'\ge m$ and
$m'\ge m(D-n)/(D-m)-O_C(\sqrt n)$. Its deletion order continues the order
already chosen. Induction therefore gives
\[
 \sum_{j=0}^{r-1} D_{jn+1}\ge
 D+(r-1)^2\frac{m(D-n)}{D-m}-\binom{r-1}{2}n-O_{C,r}(\sqrt n).
\]
Since $D\ge rm$, we have
\begin{equation}\label{eq:block-product}
 D+(r-1)^2\frac{m(D-n)}{D-m}-r^2m+(r-1)n
 =\frac{(D-rm)(D-rm+(r-1)n)}{D-m}\ge0.
\end{equation}
Now~\eqref{eq:blocks} follows as $\binom{r-1}2+r-1=\binom r2$.
\end{proof}

\begin{lemma}\label{lem:core}
Let $r\ge1$ and let $H\in\mathcal B_{r+1}(n)$ have $e(H)\le Cn^2$
and $N:=(r+1)n+t$ vertices. The set $A$ of its first $rn$ deleted
vertices satisfies
\begin{equation}\label{eq:core}
 \inc_H(A)\ge
 \binom{r+1}{2}n^2+\frac{r^2n^3}{2(rn+t)}-O_{C,r}(n^{3/2}).
\end{equation}
\end{lemma}

\begin{proof}
For $1\le a\le n$, apply Lemma~\ref{lem:delete} to the first $a-1$ deleted
vertices with $D:=N$. The remaining graph belongs to $\mathcal B_r(m')$
for some $m'\ge n$ satisfying~\eqref{eq:delete} with $m=n$ and $s=a-1$.
Applying Lemma~\ref{lem:blocks} to the continuation of the order gives
\begin{equation}\label{eq:paired}
 \sum_{j=0}^{r-1}D_{a+jn}\ge
 r^2n\frac{N-a+1}{N-n}-\binom r2n-O_{C,r}(\sqrt n).
\end{equation}
Summing over $a$ counts each of $D_1,\ldots,D_{rn}$ once.
Since $(N-a+1)/(N-n)=1+(n-a+1)/(rn+t)$ and
$\sum_{a=1}^{n}(n-a+1)=n(n+1)/2$, \eqref{eq:incident-sum} gives~\eqref{eq:core}.
\end{proof}

\section{Adding the last colour}\label{sec:last-colour}

We will need a variant of a special case of~\cite[Lemma~6.1]{Pikhurko03}. Since this
lemma is stated with an $o(n^2)$ error term, we give a self-contained proof with a more explicit error bound. It follows the lines of the proof in~\cite{Pikhurko03} with a few minor simplifications.

\begin{lemma}\label{lem:last}
Let $G\in\mathcal B_k(n)$, where $k\ge3$ and $e(G)\le Cn^2$. Choose $U\subseteq V(G)$ maximising $n|U|-e(G[U])$ and,
subject to this, minimising $|U|$. Put $T:=V(G)\setminus U$,
$H:=G[T]$ and $t:=|T|-(k-1)n$. Then $H\in\mathcal B_{k-1}(n)$,
$t\ge1$ and, for every $(k-2)n$-set $A\subseteq T$,
\begin{equation}\label{eq:last}
 e(G)\ge\inc_H(A)+(k-1)n^2+nt+\frac{n^3}{2(n+t)}-O_C(n^{3/2}).
\end{equation}
\end{lemma}

\begin{proof}
Removing a vertex $v$ from $U$ changes $n|U|-e(G[U])$ by $d_U(v)-n$, which
is strictly negative by the choice of $U$. Similarly, adding
$v\in T$ gives $n-d_U(v)\le0$. Thus $\Delta(G[U])<n$ and
$d_U(v)\ge n$ for every $v\in T$. 
As in~\eqref{eq:spare} (that is, by giving $U$ its own colour), we have
that $H\in\mathcal B_{k-1}(n)$. Thus $t\ge1$ by~\eqref{eq:lovasz}.
Also, $T$ maximises $\inc_G(T)-n|T|$, since this is equal to
$n|U|-e(G[U])$ plus the constant term $e(G)-n|V(G)|$. Hence for every $P\subseteq V(G)$,
\begin{equation}\label{eq:potential}
 \inc_G(P)\le \inc_G(T)+n(|P|-|T|).
\end{equation}

Take any $(k-2)n$-subset $A\subseteq T$. Roughly speaking, the main idea for proving the remaining inequality~\eqref{eq:last} is to add $n$ vertices of high degree to $A$ and apply~\eqref{eq:potential} with $P$ being the enlarged set.

Let us provide a formal proof. Let $u:=|T\setminus A|=n+t$ and
\begin{equation}\label{eq:target}
 L_i:=n+\frac{n(n-i+1)}u,
 \qquad\text{for $1\le i\le n$}.
\end{equation}
(Note that this is the main term in~\eqref{eq:delete} for $m=n$, $s=i-1$ and
$D=n+u$.) 

Starting with $B:=\varnothing$, repeatedly add to $B$ a vertex of
$T\setminus(A\cup B)$ with at least $n+u-|B|$ neighbours outside
$A\cup B$. Stop when $|B|=n$ or no such vertex remains. Put
$b:=|B|$. As $u\ge n$, the $i$-th step encounters at least
$n+u-i+1\ge n+(n-i+1)\ge L_i$ new edges. Thus
\begin{equation}\label{eq:high}
 \inc_{G-A}(B)\ge\sum_{i=1}^{b}L_i .
\end{equation}

We will prove~\eqref{eq:cross} and~\eqref{eq:tail}. The definitions of $h$ and $Z$ in them depend on whether $b<n$ or $b=n$.

We consider first the (more difficult) case that $b<n$. Choose a $(k-2)n$-subset $A'$ of $A\cup B$
maximising $\inc_G(A')$, and put
\[
 R:=(A\cup B)\setminus A',\qquad F:=G-A',\qquad
 D:=\Delta(F)\qquad\text{and}\qquad h:=\max\{0,D-n-u\}.
\]
As $A'$ can be split into $k-2$ classes of size $n$, we have
$F\in\mathcal B_2(n)$, whence $D\ge2n$ by~\eqref{eq:lovasz}.

Let us prove that there is a set $Z\subseteq V(G)\setminus(A\cup B)$ of size $n-b$ such that
\begin{align}
 e(A,U)&\ge (k-2)n^2+(n-b)h,\label{eq:cross}\\
 \inc_{G-A-B}(Z)&\ge\sum_{i=b+1}^{n}L_i-(n-b)h-O_C(n^{3/2}).\label{eq:tail}
\end{align}

First we prove~\eqref{eq:cross}. It holds if $h=0$ since every vertex of $T\supseteq A$ has at least $n$ neighbours in $U$. So suppose that $h>0$. 
Let a vertex $z\in V(F)$ have degree $D$ in $F$.
Each vertex of $U$ has degree less than $n+u$ in $F$, as only $u$
vertices of $T$ remain. The same holds for each vertex of
$T\setminus(A\cup B)$ by the stopping rule, since $F-R=G-(A\cup B)$
and $|R|=b$. Thus $z\in R$.
By the choice of $A'$, exchanging $z$ with any $x\in A'$ cannot
decrease $e(F)$. As we remove the $D$ edges at $z$, the vertex $x$ must have at
least $D$ neighbours in $V(F)\setminus\{z\}$, of which at most $u$
belong to $T$. Thus $d_U(x)\ge D-u=n+h$. Now~\eqref{eq:cross}
follows since $|A\cap A'|\ge (k-2)n-b\ge n-b$ and every vertex of
$A$ has at least $n$ neighbours in $U$.

It remains to construct $Z$ satisfying~\eqref{eq:tail}. In the graph $F$, delete $R$ and then repeatedly delete a vertex of maximum
current degree until $n$ vertices in all have been deleted. Let $Z$
consist of the $n-b$ vertices deleted after $R$. When $i-1$ vertices
have been deleted, with $b<i\le n$, apply Lemma~\ref{lem:delete} to $F$
with this whole set of $i-1$ vertices. Since a graph in
$\mathcal B_1(m')$ has maximum degree at least $m'$ and $D-n\le u+h$,
the next degree is at least
\[
 n+\frac{n(n-i+1)}{D-n}-O_C(\sqrt n)
 \ge n+\frac{n(n-i+1)}{u+h}-O_C(\sqrt n)
 \ge L_i-h-O_C(\sqrt n).
\]
Summing for $b<i\le n$ gives~\eqref{eq:tail}.

In the other case $b=n$, we take $h:=0$ and $Z:=\varnothing$. Then both
\eqref{eq:cross} and~\eqref{eq:tail} trivially hold.

Put $P:=A\cup B\cup Z$. Counting edges as they are first met and
using~\eqref{eq:high}, \eqref{eq:cross} and~\eqref{eq:tail}, we get
\begin{align*}
 \inc_G(P)
 &=\inc_H(A)+e(A,U)+\inc_{G-A}(B)+\inc_{G-A-B}(Z)\\
 &\ge\inc_H(A)+(k-2)n^2+\sum_{i=1}^{n}L_i-O_C(n^{3/2})\\
 &\ge\inc_H(A)+(k-1)n^2+\frac{n^3}{2u}-O_C(n^{3/2}).
\end{align*}
Using this, $|T|-|P|=t$ and \eqref{eq:potential}, we obtain~\eqref{eq:last}.
\end{proof}

\section{Completing the proofs}

\begin{proof}[Proof of Theorem~\ref{thm:main}]
Take $G\in\mathcal B_k(n)$ of size $b_k(n)$. By~\eqref{eq:split}
we can take $C:=k^2$. With the notation of Lemma~\ref{lem:last},
choose $A$ by applying Lemma~\ref{lem:core} with $r:=k-2$ to $H$ and put $y:=t/n$.
Substituting~\eqref{eq:core} into~\eqref{eq:last} gives
\begin{align}
 \frac{e(G)}{n^2}
 &\ge\binom k2+y+\frac{(k-2)^2}{2(k-2+y)}+\frac{1}{2(1+y)}
      -O_k(n^{-1/2})\notag\\
 &\ge\binom k2+\frac{k-1}{2}-O_k(n^{-1/2})
 =\frac{k^2-1}{2}-O_k(n^{-1/2}),\label{eq:finish}
\end{align}
where we used $x^2/(x+y)\ge x-y$ for $x=1$ and $x=k-2$. Together with
\eqref{eq:split} this proves the theorem.
\end{proof}

\begin{proof}[Proof of Corollary~\ref{cor:ramsey}]
For every graph $F$ of chromatic number $s\ge2$ we have
\begin{equation}\label{eq:partition}
 \hat r(K_{1,n},F)\ge b_{s-1}(n).
\end{equation}
Indeed, if $G\notin\mathcal B_{s-1}(n)$, colour the edges inside the
parts of a witnessing partition blue and all others red. There is no
blue $K_{1,n}$ and the red graph is $(s-1)$-partite. For $F=F_n$,
Theorem~\ref{thm:main} with $k=s-1$ now gives the required lower bound.

For the upper bound fix $\varepsilon>0$ and let
$u:=\lceil(s-2+\varepsilon)n\rceil$. By~\cite[Lemma~2.1]{Pikhurko03},
for all large $n$ the join of $K_u$ and an independent $n$-set forces
a blue $K_{1,n}$ or a red complete $s$-partite graph with
$\lfloor c\log n\rfloor$ vertices in each part, where
$c=c(s,\varepsilon)>0$. As $|V(F_n)|=o(\log n)$, we can map the
classes of a proper $s$-colouring of $F_n$ into distinct parts.
The host has $\binom u2+un$ edges. Dividing
by $n^2$ and letting first $n\to\infty$ and then $\varepsilon\to0$
gives the desired coefficient $(s-2)^2/2+s-2=s(s-2)/2$.
\end{proof}

\section{Concluding Remarks}\label{sec:conclusion}

One cannot prove Theorem~\ref{thm:main} by lower bounding each $D_i$ separately and then summing up these bounds as in~\eqref{eq:incident-sum}.
Indeed, fix $k\ge3$ and $n\ge2$ and put $N:=(k+1)n+1$.
Let $c_i$ be any lower bound on $D_i$ valid for every deletion order of
every $N$-vertex graph in $\mathcal B_k(n)$. Then
\begin{equation}\label{eq:pointwise}
 \sum_{i=1}^{N}c_i\le e(S_k(n))-\left\lfloor\frac{(n-2)^2}{4}\right\rfloor,
\end{equation}
 that is, this method gives a lower bound which is by $\Omega(n^2)$ smaller than the correct leading term in Theorem~\ref{thm:main}. 

Let us prove~\eqref{eq:pointwise}. Note that $S_k(n)$ with $n$ isolated vertices added has $D_i=kn-i+1$
for $1\le i\le(k-1)n+1$ and $D_i=0$ thereafter. For
$(k-2)n+1<i\le (k-1)n$, take instead the join of $K_{i-1}$ and a complete
bipartite graph on $N-i+1$ vertices with its sides as equal as possible.
In any vertex $k$-colouring avoiding a monochromatic $K_{1,n}$, each class meeting $K_{i-1}$ has size at most $n$.
As $(k-2)n<i-1$ and $kn<N$, exactly $k-1$ classes meet $K_{i-1}$. The remaining class has size
at least $2n+1$ and meets both sides, since neither has more than
$\lceil3n/2\rceil$ vertices. But then at most $n-1$ of its vertices
can lie on either side, a contradiction.
We can delete the $i-1$ universal vertices of the clique first, so this graph shows that
$c_i\le\lceil(N-i+1)/2\rceil$. Writing $j:=(k-1)n-i$, the improvement
over the first example is $\lfloor j/2\rfloor$. Summing this over
$0\le j\le n-2$ gives~\eqref{eq:pointwise}.

As discussed in~\cite[p.~223]{Pikhurko03}, it is plausible that for every fixed $k\ge3$
\begin{equation}\label{eq:exact}
 b_k(n)\ge \binom{kn+1}{2}-\binom n2,\qquad\text{for all $n\ge n_0(k)$}.
\end{equation}

The inequality in~\eqref{eq:exact}, if true, would give the exact value of $b_k(n)$ and 
$\hat r(K_{1,n},K_{k+1})$ in the corresponding range,  cf~\cite[Conjecture~1]{FaudreeSheehan83}.
Note that~\eqref{eq:exact} cannot hold for every $n$ as the following example (which appears in Faudree and Sheehan~\cite[Theorem~1]{FaudreeSheehan83}) shows. For even $2\le n\le k$, let $G$ be $K_{kn+1}$ with a maximum matching removed. Then $G\in\mathcal B_k(n)$: an $(n+1)$-subset $U$ of a largest colour class has
a vertex unmatched within it (as $n+1$ is odd) and this vertex is adjacent to each of the other $n$ vertices of~$U$. Also, the size of $G$ is by $kn/2-\binom n2=n(k-n+1)/2>0$ smaller than $e(S_k(n))$.

ChatGPT 6.3 Astra (in the ultra mode) claims to have proved~\eqref{eq:exact}. However, its purported proof is rather long and complicated, and relies on verifying a number of inequalities by a computer code (even when the task is restricted to proving the first open case $k=3$ only). The author is not likely to pursue this direction in the near future.

\section*{Acknowledgements}
Oleg Pikhurko was supported by ERC Advanced Grant 101020255 and by
grants of access to AI models through the ChatGPT for Academic
Researchers Program and Claude Team Plan for Scientists.

\section*{AI disclosure} The proof of Theorem~\ref{thm:main} was obtained by ChatGPT 6.2 Astra and the author's role was essentially to rearrange it so that the new key ideas not present in the previous work are clear and to improve the presentation. Generative AI was also used to help in writing and proofreading the paper. The author takes full responsibility for the correctness of the proofs and the content of the paper.

\end{document}